\documentclass[11pt]{amsart}
\usepackage[utf8]{inputenc}
\usepackage{mathtools}
\usepackage{tikz-cd}
\usetikzlibrary{cd}
\tikzcdset{row sep/normal=1.5cm}
\tikzcdset{column sep/normal=1.5cm}
\usepackage{float}
\usepackage{graphicx} % Required for inserting images
\usepackage{amssymb}
\usepackage{amsthm}
\usepackage[colorlinks,allcolors=blue]{hyperref}
\usepackage{enumitem}

\theoremstyle{plain}

\newtheorem*{theorem*}{Theorem}
\newtheorem{theorem}{Theorem}[section]
\newtheorem*{lemma*}{Lemma}
\newtheorem{lemma}[theorem]{Lemma}
\newtheorem*{corollary*}{Corollary}

\newtheorem{fact}[theorem]{Fact}
\newtheorem{proposition}[theorem]{Proposition}

\newcounter{introresult}

\newtheorem{introtheorem}[introresult]{Theorem}

\theoremstyle{definition}
\newtheorem{example}[theorem]{Example}
\theoremstyle{definition}
\newtheorem{definition}[theorem]{Definition}
\theoremstyle{definition}
\newtheorem{notation}[theorem]{Notation}
\theoremstyle{definition}
\newtheorem{convention}[theorem]{Convention}

\theoremstyle{remark} 
\newtheorem{remark}[theorem]{Remark}

\theoremstyle{definition}
\newtheorem*{question}{Question}

\usepackage{etoolbox}

\newcounter{claim}
\newcommand{\claimnumber}{}

\newenvironment{claim}
{%
    \refstepcounter{claim}%
    \xdef\claimnumber{\theclaim}%
    \par\medskip
    \noindent\textbf{Claim \claimnumber.}\ %
}
{%
    \par\medskip
}

\newenvironment{claimproof}
{%
    \par\medskip
    \noindent\textit{Proof of Claim \claimnumber.}\ %
    \pushQED{\qed}
}
{%
    \popQED
    \par\medskip
}

\AtBeginEnvironment{proof}{\setcounter{claim}{0}}

\newenvironment{claim*}
{%
    \par\medskip
    \noindent\textbf{Claim.}\ %
}
{%
    \par\medskip
}

\def\ind{\mathrel{\raise0.2ex\hbox{\ooalign{\hidewidth$\vert$\hidewidth\cr\raise-0.9ex\hbox{$\smile$}}}}}

\def\Ind#1#2{#1\setbox0=\hbox{$#1x$}\kern\wd0\hbox to 0pt{\hss$#1\mid$\hss}
\lower.9\ht0\hbox to 0pt{\hss$#1\smile$\hss}\kern\wd0}
\def\Notind#1#2{#1\setbox0=\hbox{$#1x$}\kern\wd0\hbox to
0pt{\mathchardef\nn="0236\hss$#1\nn$\kern1.4\wd0\hss}\hbox 
to 0pt{\hss$#1\mid$\hss}\lower.9\ht0
\hbox to 0pt{\hss$#1\smile$\hss}\kern\wd0}

\title{Coarsely bounded automorphism groups of metric structures}
\author{Abdelrahman Moussa}
\date{}

\begin{document}

\thanks{Research supported by the Agence Nationale de la Recherche (ANR) under the project \url{https://doi.org/10.67599/ANR-25-CE40-5294}.}

\begin{abstract}
    We characterize the coarse boundedness of the automorphism group of a separable metric structure in terms of the orbits of the action of the group on the structure, generalizing an analogous characterization by Rosendal for the coarse boundedness of automorphism groups of classical countable structures. We then use our characterization to study a class of semidirect products that arise naturally as automorphism groups of metric and classical structures, and we obtain another characterization of coarse boundedness for elements of this class. As a corollary, we deduce that the automorphism group of a separable model $M$ of a locally $\aleph_0$-categorical theory is coarsely bounded if and only if $M$ is saturated. Finally, we show that the automorphism group of the separable saturated model of an $\aleph_0$-stable theory is coarsely bounded, generalizing an analogous result of Rosendal in the classical setting.
\end{abstract}

\maketitle

\tableofcontents

\section*{Introduction}

The study of the coarse geometry of topological groups has seen many recent developments. Coarse structures were defined by Roe in \cite{Roe}, and they were then utilized by Rosendal \cite{Rosendal}, who defined the coarsely bounded sets of a topological group to be those sets that are bounded under every continuous left-invariant metric. Consequently, he was able to generalize results and machinery of geometric group theory from discrete groups to more general topological groups. A particular class of examples to which the applications of this theory is especially interesting is that of Polish groups (see \cite{Rosendal} for more details). We are primarily interested in \cite[Chapter 6]{Rosendal}, where Rosendal studies the relationship between a countable structure in the sense of model theory, or the theory of said structure, and the coarse geometry of the automorphism group of this structure or the coarse geometry of automorphism groups of structures elementarily equivalent to it. It is known that automorphism groups of countable structures are Polish groups, so they are particularly amenable to the analysis of their large scale geometry.

Indeed, working in classical first-order logic, Rosendal studied the coarse-geometric properties of the automorphism group of a countable structure in terms of the orbits of the action of the group on the structure. Moreover, he showed that in some cases, only model-theoretic properties of a structure and its theory can provide much information on the coarse geometry of the automorphism group; for example, he showed that the automorphism group of a countable saturated model of an $\aleph_0$-stable theory is coarsely bounded. Results establishing the coarse boundedness of certain automorphism groups have also appeared outside of model theory (see \cite{DHK}).

In \cite{Local}, building on work of Zielinski on locally Roelcke precompact Polish groups \cite{Zielinski}, Ben Yaacov and Tsankov define locally $\aleph_0$-categorical theories. Their aim was to generalize the known notion of $\aleph_0$-categoricity. By utilizing the coarse geometry of the automorphism groups of the local models of locally $\aleph_0$-categorical theories, they show that two such theories are bi-intepretable if and only if the automorphism groups of their local models are isomorphic as topological groups (see \cite[Theorem 5.7]{Local}), generalizing Coquand's theorem from the $\aleph_0$-categorical to the locally $\aleph_0$-categorical setting.

The current paper has two goals. The first is to initiate the study of the relationship between model theory and coarse geometry in the context of continuous first-order logic that was first introduced by Ben Yaacov and Usvyatsov in \cite{BU} (see \cite{BBHU} for a detailed introduction to the subject). The automorphism group of the separable structures are Polish groups like their classical counterpart of automorphism groups of countable structures. But moreover, by a construction of Melleray \cite{Melleray}, every Polish group can be realized as the automorphism group of a separable structure, and we will be using this construction and variations thereof to show that we can study geometric properties of some classes of Polish groups by finding appropriate separable structures that have these structures as automorphism groups. The second goal is to apply this new machinery to study the automorphism groups of separable models of locally $\aleph_0$-categorical theories and other automorphism groups.

We will work in continuous first-order logic, and we will follow the convention in \cite{Local} of allowing our predicates to take values in the compact interval $[-\infty,\infty]$. In particular, we allow metrics to take values in this interval. Our focus will be on proving the coarse boundedness of some classes of automorphism groups of metric and classical structures. We will extend Rosendal's characterization of coarse boundedness of an automorphism group of a countable model in classical first-order logic to automorphism groups of separable models in continuous first-order logic.

\begin{introtheorem}[Theorem \ref{Theorem 1}]
    Let M be a separable model and $G=\mathrm{Aut}(M)$. The following are equivalent:
    \begin{enumerate}
        \item $G$ is coarsely bounded.
        \item For every $\bar{b}\in M^n$ and $\epsilon>0$, there exists a finite, reflexive, and symmetric set $S\subseteq W_{G,\bar{b}}$ such that the graph $\Gamma_{\bar{b},S,\epsilon}$ has finite diameter.
        \item For every $\bar{b}\in M^n$, there exists a compact set $S\subseteq[\bar{b}]^2/\!\!/G$ such that for every $\epsilon>0$, the graph $\Gamma_{\bar{b},S,\epsilon}$ has finite diameter.
    \end{enumerate}
\end{introtheorem}

Using this characterization, we study the coarse boundedness of a class of semidirect products of Polish groups. Studying this class is motivated by several automorphism groups that arise naturally in model theory, as we will show in the examples and results that will follow.

\begin{introtheorem}[Theorem \ref{Theorem 2}]
    Let $G$ be a Polish group, $X$ be a countable set, and $H$ be a closed subgroup of $S_X$. Then, $H\ltimes G^X$ is coarsely bounded if and only if the following two conditions hold:
    \begin{itemize}
        \item $H$ is coarsely bounded.
        \item $G$ is coarsely bounded or for every $x\in X$, $H\cdot x$ is infinite.
        
    \end{itemize}
\end{introtheorem}

Given a locally $\aleph_0$-categorical theory $T$, we will show that the automorphism group of any separable model $M\models T$ takes the form $S_X\ltimes G^X$ where $G$ is the automorphism group of the local model of $T$, $X$ is countable, and $S_X$ is the symmetric group of $X$. We will use this to show that the automorphism groups of the non-saturated separable models of $T$ are locally Roelcke precompact (this was already known for the local model; see \cite[Corollary 3.12]{Local}). The preceding theorem will then allow us to show that the saturated model of $T$ is the only model of its theory that has a coarsely bounded automorphism group. Combining the results mentioned in this paragraph with the fact that automorphism groups of $\aleph_0$-categorical structures are Roelcke precompact will allow us to get the following theorem.

\begin{introtheorem}[Theorem \ref{Theorem 3}]
    Let $T$ be a locally $\aleph_0$-categorical theory, $M$ be a separable model of $T$, and $G=\mathrm{Aut}(M)$. Then,
    \begin{itemize}
        \item $G$ is locally Roelcke precompact if and only if $M$ is non-saturated or $T$ is $\aleph_0$-categorical.
        \item $G$ is coarsely bounded if and only if $M$ is saturated.
    \end{itemize}
\end{introtheorem}

Rosendal \cite[Theorem 6.26]{Rosendal} showed that the automorphism group of the countable saturated model of an $\aleph_0$-stable theory is coarsely bounded. In the last section of this paper, we generalize this result to continuous logic.

\begin{introtheorem}[Theorem \ref{Theorem 4}]
    Let $M$ be the separable saturated model of an $\aleph_0$-stable theory. Then $\mathrm{Aut}(M)$ is coarsely bounded.
\end{introtheorem}

\textbf{Acknowledgements.} I would like to thank my PhD supervisor Itaï Ben Yaacov for many helpful discussions, Christian Rosendal for an exchange and helpful comments, and Ibrahim Abdelaziz for providing a useful reference.

\textbf{AI disclosure.} OpenAI's GPT-5.6 and GPT-6 were used for literature search. Apart from this, the research in this paper was conducted without using LLMs. All of the text in this paper was written by the author.

\section{Characterizing coarse boundedness using orbits}

Throughout, we will be using the following characterization of coarsely bounded subsets in a class of topological groups subsuming that of Polish groups (see \cite[Proposition 2.15]{Rosendal} for a proof and for other characterizations).

\begin{fact}\label{Characterization of CB sets in Polish groups}
Let $G$ be a topological group that is countably generated over every identity neighbourhood. Then, a subset $A\subseteq G$ is coarsely bounded if and only for every identity neighbourhood $U$, there exists a finite set $F$ and a natural number $n$ such that $G\subseteq(FU)^n$.
\end{fact}

\begin{notation}\label{Metric}
    Let $M$ be a separable structure, $\bar{b}\in M^n$, $A\subseteq M^m$, $G=\text{Aut}(M)$, and $\epsilon>0$.
    \begin{enumerate}[label=(\roman*)]
        \item We denote the closure of the orbit $G\cdot\bar{b}$ by $[\bar{b}]_G$. We will omit the subscript when it is clear from the context.
        \item We equip the set $\{[\bar{a}]:\bar{a}\in A\}$ with the distance
        $$d^\prime([\bar{a}_1],[\bar{a}_2])=\inf\{d(\bar{u},\bar{v}):\bar{u}\in[\bar{a}_1],\bar{v}\in[\bar{a}_2]\}.$$ We denote the resulting metric space by $A/\!\!/G$.
        \item We denote the metric space $(G\cdot\bar{b})^2/\!\!/G$ by $W_{G,\bar{b}}$.
        \item We denote the set $\{g\in G:d(\bar{b},g\bar{b})<\epsilon\}$ by $V_{\bar{b},\epsilon}$.
    \end{enumerate}
    
\end{notation}

\begin{definition}
    Let $M$ be a separable structure, $\bar{b}\in M^n$, $G=\mathrm{Aut}(M)$, $\epsilon>0$, and $S\subseteq W_{G,\bar{b}}$.
     \begin{enumerate}[label=(\roman*)]
        \item For any $g\in G$, we define the \textit{transpose} $[\bar{b},g\bar{b}]^T$ of $[\bar{b},g\bar{b}]$ as $[g\bar{b},\bar{b}]$.
        \item We define the \textit{transpose} $S^T$ of $S$ as $\{s^T:s\in S\}$.
        \item We say $S$ is \textit{reflexive} if $S$ contains $[\bar{b},\bar{b}]$.
        \item We say $S$ is \textit{symmetric} if $S=S^T$.
        \item We define the \textit{symmetrization} Symm$(S)$ of $S$ as $S\cup S^T\cup[\bar{b},\bar{b}]$.
    \end{enumerate} 
\end{definition}

\begin{definition}\label{Graph}
    Let $M$ be a separable structure, $\bar{b}\in M^n$, $G=\text{Aut}(M)$, $\epsilon>0$, and $S\subseteq[\bar{b}]^2/\!\!/G$. We define the graph $\Gamma_{M,\bar{b},S,\epsilon}$ (we write $\Gamma_{\bar{b},S,\epsilon}$ when it is clear what $M$ is) as following:
    \begin{itemize}
        \item The vertex set is $G\cdot\bar{b}$.
        \item Given two vertices $g\bar{b}$ and $h\bar{b}$, we define $(g\bar{b},h\bar{b})$ to be an edge if $$d^\prime([g\bar{b},h\bar{b}],S)<\epsilon.$$
    \end{itemize}
    We use $d_{\bar{b},S,\epsilon}$ to denote the graph distance in $\Gamma_{\bar{b},S,\epsilon}$.

\end{definition}

Throughout the paper, we will mostly deal with graphs of the form $\Gamma_{\bar{b},S,\epsilon}$ where $S\subset W_{G,\bar{b}}$. Consider the metric $d^\prime$ on $[\bar{b}]^2/\!\!/G$. If the map $G\to G\cdot\bar{b}$ defined by $g\mapsto g\bar{b}$ is a topological embedding, then $[\bar{b}]^2/\!\!/G$ can be identified with the Roelcke completion $R(G)$ of $G$ and the metric $d^\prime$ is compatible with the Roelcke uniformity. Compare this with the situation where instead of $\bar{b}$ we take an infinite tuple $\xi$ that enumerates a dense subset of $M$. In the latter situation, the identification would always hold (see \cite[Lemma 2.3]{WAP}).

\begin{lemma}\label{Symm Compact}
    Let $M$ be a separable structure, $\bar{b}\in M^n$, $G=\mathrm{Aut}(M)$, $\epsilon>0$, and $S\subseteq W_{G,\bar{b}}$.
    \begin{enumerate}[label=\normalfont(\roman*)]
    \item If $s\in S$, then $B_\epsilon(s^T)=B_\epsilon(s)^T$ for all $\epsilon>0$, where $$B_\epsilon(s)=\{s^\prime\in W_{G,\bar{b}}:d^\prime(s,s^\prime)<\epsilon\}.$$
    \item If $S$ is finite (resp. totally bounded), then Symm$(S)$ is finite (resp. totally bounded).
    \end{enumerate}
\end{lemma}

\begin{proof}
    For (i): Let $s=[\bar{b},g\bar{b}]$, and let $h\in G$ be arbitrary. Then, $$[h\bar{b},\bar{b}]\in B_\epsilon(s^T)$$ if and only if $$d^\prime([h\bar{b},\bar{b}],[g\bar{b},\bar{b}])<\epsilon$$ if and only if $$d^\prime([\bar{b},g\bar{b}],[\bar{b},h\bar{b}])<\epsilon$$ if and only if $$[h\bar{b},\bar{b}]\in B_\epsilon(s)^T.$$

    For (ii): If $|S|=m$, then $$|\text{Symm}(S)|=|S\cup S^T\cup\{[\bar{b},\bar{b}]\}|\leq 2m+1.$$

    Now, assume that $S$ is totally bounded. Since the union of finitely many totally bounded sets is totally bounded, it suffices to show that $S^T$ is totally bounded. Let $\epsilon>0$ be arbitrary. Since $S$ is totally bounded, there exist $s_0,\ldots,s_{m-1}\in S$ such that $$S\subseteq\bigcup_{0\leq i<m}B_\epsilon(s_i).$$ Let $s^T\in S^T$ be arbitrary. Then, there exists $0\leq i<m$ such that $s^T\in B_\epsilon(s_i)^T$. By (i), $s^T\in B_\epsilon(s_i^T)$. Therefore, $$S^T\subseteq\bigcup_{0\leq i<m}B_\epsilon(s_i^T),$$ and so $S^T$ is totally bounded.
\end{proof}

\begin{lemma}\label{Graph is undirected}
    Let $M$ be a separable structure, $\bar{b}\in M^n$, $G=\mathrm{Aut}(M)$, $\epsilon>0$, and $S\subseteq W_{G,\bar{b}}$ be reflexive and symmetric. Then, the graph relation of $\Gamma_{\bar{b},S,\epsilon}$ is reflexive and symmetric.
\end{lemma}

\begin{proof}
    Let $g,h\in G$ be arbitrary. Since $[g\bar{b},g\bar{b}]=[\bar{b},\bar{b}]\in S$, $$d^\prime([g\bar{b},g\bar{b}],S)=0<\epsilon.$$ Hence, $(g\bar{b},g\bar{b})$ is an edge in $\Gamma_{\bar{b},S,\epsilon}$. Therefore, the graph relation of $\Gamma_{\bar{b},S,\epsilon}$ is reflexive.
    
    If $(g\bar{b},h\bar{b})$ is an edge in $\Gamma_{\bar{b},S,\epsilon}$, then $d^\prime([g\bar{b},h\bar{b}],S)<\epsilon$ Thus, there exists $k\in G$ such that $[\bar{b},k\bar{b}]\in S$ and $$d^\prime([g\bar{b},h\bar{b}],[\bar{b},k\bar{b}])<\epsilon.$$ By symmetry of $S$, $[k\bar{b},\bar{b}]\in S$. Observe that $$d^\prime([h\bar{b},g\bar{b}],[k\bar{b},\bar{b}])<\epsilon.$$ Thus, $(h\bar{b},g\bar{b})$ is an edge in $\Gamma_{\bar{b},S,\epsilon}$. Therefore, the graph relation of $\Gamma_{\bar{b},S,\epsilon}$ is symmetric.
\end{proof}

\begin{lemma}\label{Roelcke Distance}
    Let $M$ be a separable structure, $\bar{b}\in M^n$, $G=\mathrm{Aut}(M)$, and $\epsilon>0$. Then for any $g,f\in G$, $d^\prime([\bar{b},g\bar{b}],[\bar{b},f\bar{b}])<\epsilon$ if and only if $g\in V_{\bar{b},\epsilon}f V_{\bar{b},\epsilon}$.   
\end{lemma}

\begin{proof}
    $(\Rightarrow)$: Since $d^\prime([\bar{b},g\bar{b}],[\bar{b},f\bar{b}])<\epsilon$, we can find $v_1$ such that $$d(v_1\cdot(\bar{b},g\bar{b}),(\bar{b},f\bar{b}))<\epsilon.$$ Thus, $v_1\in V_{\bar{b},\epsilon}$. Since $d(v_1g(\bar{b}),f(\bar{b}))<\epsilon$, we get $d(f^{-1}v_1g(\bar{b}),\bar{b})<\epsilon$. Let $v_2=f^{-1}v_1g$. It follows that $v_1g=fv_2$, and hence $g=v_1^{-1}fv_2$. Therefore, $g\in V_{\bar{b},\epsilon}fV_{\bar{b},\epsilon}$.

    $(\Leftarrow)$: Observe that $g\in V_{\bar{b},\epsilon}fV_{\bar{b},\epsilon}$ implies that there exist $v_1$ and $v_2$ in $V_{\bar{b},\epsilon}$ such that $v_1g=fv_2^{-1}$. This implies that $$d(v_1g(\bar{b}),f(\bar{b}))=d(fv_2^{-1}(\bar{b}),f(\bar{b}))=d(v_2^{-1}(\bar{b}),\bar{b})<\epsilon.$$ Thus, $d(v_1g(\bar{b}),f(\bar{b}))<\epsilon$. Since $v_1\in V_{\bar{b},\epsilon}$, we get $$d(v_1\cdot(\bar{b},g\bar{b}),(\bar{b},f\bar{b}))<\epsilon.$$ Therefore, \[d^\prime([\bar{b},g\bar{b}],[\bar{b},f\bar{b}])<\epsilon.\qedhere\]
\end{proof}

\begin{lemma}\label{Graph Distance}
    Let $M$ be a separable structure, $G=\mathrm{Aut}(M)$, $\bar{b}\in M^n$, $\epsilon>0$, and $S\subseteq W_{G,\bar{b}}$ be reflexive and symmetric. For every $s\in S$, let $g_s\in G$ be such that $[\bar{b},g_s\bar{b}]=s$. Let $F_S=\{g_s:s\in S\}$. Then $d_{\bar{b},S,\epsilon}(g\bar{b},h\bar{b})\leq m$ if and only if $g^{-1}h\in(V_{\bar{b},\epsilon}F_SV_{\bar{b},\epsilon})^m$.
\end{lemma}

\begin{proof}
    $(\Rightarrow)$: Since $d_{\bar{b},S,\epsilon}(g\bar{b},h\bar{b})\leq m$, there exists a path $$g\bar{b}=k_0\bar{b},\ldots,k_\ell\bar{b}=h\bar{b}$$ in $\Gamma_{\bar{b},S,\epsilon}$ with $\ell\leq m$. For every $\ell<r\leq m$, define $k_r=k_\ell$. By Lemma \ref{Graph is undirected}, the graph relation of $\Gamma_{\bar{b},S,\epsilon}$ is reflexive. Hence, $$g\bar{b}=k_0\bar{b},\ldots,k_\ell\bar{b},\ldots,k_m\bar{b}=h\bar{b}$$ is a path in $\Gamma_{\bar{b},S,\epsilon}$. Thus, for every $0\leq i<m$, $$d^\prime([k_i\bar{b},k_{i+1}\bar{b}],S)<\epsilon.$$ So, there exists an element $s\in S$ such that $$d^\prime([k_i\bar{b},k_{i+1}\bar{b}],s)<\epsilon.$$ That is, $$d^\prime([k_i\bar{b},k_{i+1}\bar{b}],[\bar{b},g_s\bar{b}])<\epsilon.$$ By Lemma \ref{Roelcke Distance}, $k_i^{-1}k_{i+1}\in V_{\bar{b},\epsilon}g_sV_{\bar{b},\epsilon}$. Therefore, $$g^{-1}h=k_0^{-1}k_m=k_0^{-1}k_1k_1^{-1}\ldots k_{m-1}k_{m-1}^{-1}k_m\in(V_{\bar{b},\epsilon}F_SV_{\bar{b},\epsilon})^m.$$

    $(\Leftarrow)$: Since $g^{-1}h\in(V_{\bar{b},\epsilon}F_SV_{\bar{b},\epsilon})^m$, there exist $v_1,\ldots,v_m\in V_{\bar{b},\epsilon}F_SV_{\bar{b},\epsilon}$ such that $h=gv_1\ldots v_m$. For $0\leq i\leq m$, let $k_i=gv_1\ldots v_i$. Then, $k_0=g$, $k_m=h$, and $$k_i^{-1}k_{i+1}=v_{i+1}\in V_{\bar{b},\epsilon}F_SV_{\bar{b},\epsilon}.$$ Thus, there exists $s\in S$ such that $k_i^{-1}k_{i+1}\in V_{\bar{b},\epsilon}g_sV_{\bar{b},\epsilon}$. By Lemma \ref{Roelcke Distance}, we get $$d^\prime([k_i\bar{b},k_{i+1}\bar{b}],[\bar{b},g_s\bar{b}])<\epsilon.$$ Since $[\bar{b},g_s\bar{b}]\in S$, we get that $(k_i\bar{b},k_{i+1}\bar{b})$ is an edge in $\Gamma_{\bar{b},S,\epsilon}$. Therefore, $$g\bar{b}=k_0\bar{b},\ldots,k_m\bar{b}=h\bar{b}$$ is a path of length $m$ between $g\bar{b}$ and $h\bar{b}$ in $\Gamma_{\bar{b},S,\epsilon}$.
\end{proof}

\begin{lemma}\label{Diameter=Exponent}
    Let $M$ be a separable structure, $G=\mathrm{Aut}(M)$, $\bar{b}\in M^n$, $\epsilon>0$, and $S\subseteq W_{G,\bar{b}}$ be reflexive and symmetric. For every $s\in S$, let $g_s\in G$ be such that $[\bar{b},g_s\bar{b}]=s$. Let $F_S=\{g_s:s\in S\}$. Then $G\subseteq(V_{\bar{b},S,\epsilon}F_SV_{\bar{b},S,\epsilon})^m$ if and only if $\Gamma_{\bar{b},S,\epsilon}$ has diameter $m$. 
\end{lemma}

\begin{proof}
    Observe that $G\subseteq(V_{\bar{b},\epsilon}F_SV_{\bar{b},\epsilon})^m$ if and only if for all $g,h\in G$, $g^{-1}h\in(V_{\bar{b},\epsilon}F_SV_{\bar{b},\epsilon})^m$. By Lemma \ref{Graph Distance}, the latter is true if and only if for all $g,h\in G$, $d_{\bar{b},S,\epsilon}(g\bar{b},h\bar{b})\leq m$. 
\end{proof}

The following Lemma provides us with a characterization of coarse boundedness that we will heavily use in Section 2.

\begin{lemma}\label{First equiv}
    Let M be a separable structure and $G=\mathrm{Aut}(M)$. The following are equivalent:
    \begin{enumerate}
        \item $G$ is coarsely bounded.
        \item For every $\bar{b}\in M^n$ and $\epsilon>0$, there exists a finite, reflexive, and symmetric set $S\subseteq W_{G,\bar{b}}$ such that the graph $\Gamma_{\bar{b},S,\epsilon}$ has finite diameter.
    \end{enumerate}
\end{lemma}

\begin{proof}
    Since $G$ is equipped with the product topology, sets of the form $V_{\bar{b},\epsilon}$ form a neighbourhood basis at the identity. Then, by Fact \ref{Characterization of CB sets in Polish groups}, $G$ is coarsely bounded if and only if for every $\bar{b}\in M^n$ and $\epsilon>0$, we can find $m\in\mathbb{N}$ and a finite set $F\subseteq G$ such that $G\subseteq(V_{\bar{b},\epsilon}FV_{\bar{b},\epsilon})^m$.

$(1)\Rightarrow(2)$: Let $\bar{b}\in M^n$ and $\epsilon>0$ be arbitrary. By hypothesis, $G$ is coarsely bounded. Hence, there exist $m\in\mathbb{N}$ and a finite set $F\subseteq G$ such that $G\subseteq(V_{\bar{b},\epsilon}FV_{\bar{b},\epsilon})^m$. Define $$S=\{[\bar{b},f\bar{b}]:f\in F\}.$$ By Lemma \ref{Symm Compact}(ii), Symm$(S)$ is finite. For every $s\in \text{Symm}(S)\setminus S$, define $g_s$ to be any element satisfying $[\bar{b},g_s\bar{b}]=s$. Define $$F_{\text{Symm}(S)}=F\cup\{g_s:s\in\text{Symm}(S)\setminus S\}.$$ Since $F\subseteq F_{\text{Symm}(S)}$, we get $G\subseteq(V_{\bar{b},\epsilon}F_{\text{Symm}(S)}V_{\bar{b},\epsilon})^m$. Therefore, Lemma \ref{Diameter=Exponent} implies that $\Gamma_{\bar{b},\text{Symm}(S),\epsilon}$ has diameter $m$.

$(2)\Rightarrow(1)$: Let $\bar{b}\in M^n$ and $\epsilon>0$ be arbitrary. By hypothesis, there exists a finite, reflexive, and symmetric set $S\subseteq W_{G,\bar{b}}$ such that $\Gamma_{\bar{b},S,\epsilon}$ has finite diameter. For every $s\in S$, let $g_s\in G$ be such that $[\bar{b},g_s\bar{b}]=s$. Let $F_S=\{g_s:s\in S\}$. Then, Lemma \ref{Diameter=Exponent} implies that $G\subseteq(V_{\bar{b},\epsilon}F_SV_{\bar{b},\epsilon})^m$. Since $S$ is finite, $F_S$ is finite.
\end{proof}

\begin{remark}\label{CB for discrete}
    Let $M$ be a separable structure, $\bar{b}\in M^n$, and $G=\mathrm{Aut}(M)$. Assume that the metric on $M$ is discrete, and assume that $G$ is coarsely bounded. Then, Lemma \ref{First equiv} implies that for any $\epsilon>0$, there exists a finite, reflexive, and symmetric $S\subseteq W_{G,\bar{b}}$ such that $\Gamma_{\bar{b},S,\epsilon}$ has finite diameter. If $\epsilon$ is taken to be sufficiently small, then any pair $(g\bar{b},h\bar{b})$ is an edge if and only if $[g\bar{b},h\bar{b}]\in S$. In particular, for any $\delta<\epsilon$, $\Gamma_{\bar{b},S,\delta}$ has finite diameter as well. In that case, we will drop the subscript $\epsilon$ and write $\Gamma_{\bar{b},S}$ (see also \cite[Lemma 6.6]{Rosendal}).
\end{remark}

\begin{lemma}\label{Second equiv}
    Let M be a separable structure and $G=\mathrm{Aut}(M)$. The following are equivalent:
    \begin{enumerate}
        \item For every $\bar{b}\in M^n$, there exists a totally bounded, reflexive, and symmetric set $S\subseteq W_{G,\bar{b}}$ such that for every $\epsilon>0$, the graph $\Gamma_{\bar{b},S,\epsilon}$ has finite diameter.
        \item For every $\bar{b}\in M^n$, there exists a compact set $S\subseteq[\bar{b}]^2/\!\!/G$ such that for every $\epsilon>0$, the graph $\Gamma_{\bar{b},S,\epsilon}$ has finite diameter.
        \item For every $\bar{b}\in M^n$ and $\epsilon>0$, there exists a finite, reflexive, and symmetric set $S\subseteq W_{G,\bar{b}}$ such that the graph $\Gamma_{\bar{b},S,\epsilon}$ has finite diameter.
    \end{enumerate}
\end{lemma}

\begin{proof}
    $(1)\Rightarrow(2)$: Let $\bar{b}\in M^n$ be arbitrary. By hypothesis, there exists a totally bounded, reflexive, and symmetric set $S\subseteq W_{G,\bar{b}}$ such that for every $\epsilon>0$, the graph $\Gamma_{\bar{b},S,\epsilon}$ has finite diameter. Let $S^\prime$ be the closure of $S$ in $[\bar{b}]^2/\!\!/G$. Then, $S^\prime$ is complete and totally bounded, and hence compact. Since $S\subseteq S^\prime$, the graph $\Gamma_{\bar{b},S^\prime,\epsilon}$ has finite diameter for every $\epsilon>0$.    
    
    $(2)\Rightarrow(3)$: Let $\bar{b}\in M^n$ and $\epsilon>0$ be arbitrary. Let $S$ be as in the assumption. Since $S$ is compact, $S$ is totally bounded. By total boundedness of $S$, we can find a finite subset $S_\epsilon\subseteq S$ such that for every $s\in S$, there exists $s^\prime\in S_\epsilon$ such that $d^\prime(s,s^\prime)<\frac{\epsilon}{3}$. For every $s^\prime\in S_\epsilon$, we can find, by density of $W_{G,\bar{b}}$ in $[\bar{b}]^2/\!\!/G$, an element $t_{s^\prime}$ in $W_{G,\bar{b}}$ such that $d^\prime(s^\prime,t_{s^\prime})<\frac{\epsilon}{3}$. Let $T=\{t_{s^\prime}:s^\prime\in S_\epsilon\}$, and let $g$ and $h$ be arbitrary elements of $G$. By assumption, $d_{\bar{b},S,\frac{\epsilon}{3}}(g\bar{b},h\bar{b})$ is finite. Let $$g\bar{b}=k_0\bar{b},\ldots,k_m\bar{b}=h\bar{b}$$ be the vertices of some finite path in $\Gamma_{\bar{b},S,\frac{\epsilon}{3}}$ from $g\bar{b}$ to $h\bar{b}$. Let $0\leq i<m$ be arbitrary. Then, there exists $s\in S$ such that $$d^\prime([k_i\bar{b},k_{i+1}\bar{b}],s)<\frac{\epsilon}{3}.$$ By definition of $S_\epsilon$, we can then find $s^\prime\in S_\epsilon$ such that $d^\prime(s,s^\prime)<\frac{\epsilon}{3}$, and so $$d^\prime([k_i\bar{b},k_{i+1}\bar{b}],t_{s^\prime})<\epsilon$$ by the triangle inequality. Since $g$ and $h$ were chosen arbitrarily, $\Gamma_{\bar{b},T,\epsilon}$ has finite diameter. By Lemma \ref{Symm Compact}(ii), Symm$(T)$ is as required.

    $(3)\Rightarrow(1)$: Fix $\bar{b}\in M^n$. By assumption, for every natural number $m$, we can choose a finite, reflexive, and symmetric $S_m\subseteq W_{G,\bar{b}}$ such that the graph $\Gamma_{\bar{b},S_m,\frac{1}{2^m}}$ has finite diameter, and let $s_m$ be this diameter.

    We will define a new sequence $(S_m^\prime)$. Take $S_0^\prime$ to be $S_0$. Now, assume $S_m^\prime$ is defined. For every $g\in G$, fix a finite path in $X_{\bar{b},S_m^\prime,\frac{1}{2^m}}$ connecting $\bar{b}$ and $g\bar{b}$. Let $$A_g=\{(\bar{b},h_1\bar{b}),(h_1\bar{b},h_2\bar{b}),\ldots,(h_{r_g-1}\bar{b},g\bar{b})\}$$ be the set of edges of this path. Let $B_g=\{[a]:a\in A_g\}$, and take $$S_{m+1}^\prime=S_m^\prime\cup\{x\in B_g:[\bar{b},g\bar{b}]\in S_{m+1}\}.$$

    Define $S=\bigcup_{m\in\mathbb{N}}S_m^\prime$. We claim that $S$ is totally bounded. Let $\epsilon>0$ be arbitrary, and choose $\ell$ such that $\frac{1}{2^{\ell-1}}<\epsilon$. We claim that every element of $S$ is at distance less than $\epsilon$ from some element of $S_\ell^\prime$. To see this, observe that for any $m$, the elements in $S_{m+1}^\prime\setminus S_m^\prime$ are edges in $\Gamma_{\bar{b},S_m^\prime,\frac{1}{2^m}}$, and so each element in $S_{m+1}^\prime$ is at distance less than $\frac{1}{2^m}$ from some element of $S_m^\prime$. Thus, for any $x\in S$, there exists $y\in S_\ell^\prime$ such that $$d^\prime(x,y)<\sum_{m=\ell}^\infty\frac{1}{2^m}=\frac{1}{2^{\ell-1}}<\epsilon.$$

    Now, we will show that for any $\epsilon>0$, the graph $\Gamma_{\bar{b},S,\epsilon}$ has finite diameter. We claim that it suffices to show that for every $m$, $\Gamma_{\bar{b},S_m^\prime,\frac{1}{2^m}}$ has finite diameter. If $\Gamma_{\bar{b},S_m^\prime,\frac{1}{2^m}}$ has finite diameter for every $m$, then we can take $\ell$ such that $\frac{1}{2^\ell}<\epsilon$ and we get that $\Gamma_{\bar{b},S_\ell^\prime,\epsilon}$ has finite diameter as well. So, we would get that $\Gamma_{\bar{b},S,\epsilon}$ has finite diameter since $S_\ell^\prime\subseteq S$, and we would be done. To show our claim, we proceed by induction on $m$. We know that $\Gamma_{\bar{b},S_0^\prime,1}$ has finite diameter as $S_0^\prime=S_0$. Assume that the diameter of $\Gamma_{\bar{b},S_m^\prime,\frac{1}{2^m}}$ is $s_m^\prime$. We will show that the diameter of $\Gamma_{\bar{b},S_{m+1}^\prime,\frac{1}{2^{m+1}}}$ is at most $s_{m+1}s_m^\prime$ . Consider any two elements of $G\cdot\bar{b}$. By definition of $S_{m+1}$, there exists a path $$g_0\bar{b},\ldots,g_k\bar{b}$$ between these two elements in $\Gamma_{\bar{b},S_{m+1},\frac{1}{2^{m+1}}}$ with $k\leq s_{m+1}$. Fix $0\leq i<k$. Since $(g_i,g_{i+1})$ is an edge in $X_{\bar{b},S_{m+1},\frac{1}{2^{m+1}}}$, $$d^\prime([g_i\bar{b},g_{i+1}\bar{b}],[\bar{b},g\bar{b}])<\frac{1}{2^{m+1}}$$ for some $[\bar{b},g\bar{b}]\in S_{m+1}$. Thus, $$d^\prime([g_i\bar{b},h_1\bar{b}],[\bar{b},h_1\bar{b}])<\frac{1}{2^{m+1}}$$ and $$d^\prime([h_{r_g-1}\bar{b},g_{i+1}\bar{b}],[h_{r_g-1}\bar{b},g\bar{b}])<\frac{1}{2^{m+1}}.$$ Therefore, $$g_i\bar{b},h_1\bar{b},\ldots,h_{r_g-1}\bar{b},g_{i+1}\bar{b}$$ is a path in $\Gamma_{\bar{b},S_{m+1}^\prime,\frac{1}{2^{m+1}}}$. Since $r_g\leq s_m^\prime$, we found a path between $g_0$ and $g_k$ in $\Gamma_{\bar{b},S_{m+1}^\prime,\frac{1}{2^{m+1}}}$ of length at most $s_{m+1}s_m^\prime$. By Lemma \ref{Symm Compact}(ii), Symm$(S)$ is as required.    
\end{proof}

\begin{theorem}\label{Theorem 1}
Let M be a separable structure and $G=\mathrm{Aut}(M)$. The following are equivalent:
    \begin{enumerate}
        \item $G$ is coarsely bounded.
        \item For every $\bar{b}\in M^n$ and $\epsilon>0$, there exists a finite, reflexive, and symmetric set $S\subseteq W_{G,\bar{b}}$ such that the graph $\Gamma_{\bar{b},S,\epsilon}$ has finite diameter.
        \item For every $\bar{b}\in M^n$, there exists a compact set $S\subseteq[\bar{b}]^2/\!\!/G$ such that for every $\epsilon>0$, the graph $\Gamma_{\bar{b},S,\epsilon}$ has finite diameter.
    \end{enumerate}
\end{theorem}

\begin{proof}
Follows from Lemma \ref{First equiv} and Lemma \ref{Second equiv}.
\end{proof}

\section{Coarsely bounded semidirect products and locally $\aleph_0$-categorical theories}
If we look at a separable model of the theory of the integers with the successor function, the theory of the integers as a linear order, or the theory of Urysohn's universal space, we will find out that such a model can be naturally seen as a countable collection of copies of the prime model of its theory. This results in the automorphism groups of the separable models of such theories having a unified form (see Example \ref{Example} and Proposition \ref{Proposition}). The goal of this section is to study the coarse boundedness of Polish groups having this form.

To be more precise, let $G$ be a Polish group, $X$ be a countable set, and $H$ be a closed subgroup of $S_X$ (the symmetric group of $X$). Our aim is to characterize the coarse boundedness of the group $H\ltimes G^X$, where the operation is defined by $(h_1,f_1)*(h_2,f_2)=(h_1h_2,f)$ with $f(x)=f_1(h_2(x))f_2(x)$ for all $x\in X$ and the group is equipped with the product topology. We will do so by utilizing the machinery that we developed in the previous section. Accordingly, we will need to construct a structure whose automorphism group is $H\ltimes G^X$. One obvious way to do so is to use Melleray's hat construction (see \cite{Melleray}), but it is not clear to us how our machinery could be applied in that case. Instead, we are going to construct a structure resembling the models of the theories mentioned above.

\begin{definition}\label{Constructions}
    Let $G$ be a Polish group, $X$ be a countable set, and $H$ be a closed subgroup of $S_X$.
    \begin{enumerate}[label=(\roman*)]
    \item We define the structure $X_H$ as following:
    \begin{itemize}
        \item The underlying metric space is $X$.
        \item For every $\bar{x}\in X^n$, add an $n$-ary predicate $P_{\bar{x}}$. Define \[
P_{\bar{x}}(\bar{x}^\prime)=
\begin{cases}
1, & \bar{x}^\prime\in H\cdot\bar{x},\\
0, & \text{otherwise}.
\end{cases}
\]
    \end{itemize}
    \item We define the structure $\widehat{G}_L^G$ as following:
    \begin{itemize}
        \item The underying metric space is $\widehat{G}_L$, the completion of $G$ with respect to a compatible left-invariant metric.
        \item For every $\bar{a}\in\widehat{G}_L^n$, add an $n$-ary predicate $P_{\bar{a}}$. Define $P_{\bar{a}}(\bar{b}^\prime)=d(\bar{b},G\bar{a})$ for every $\bar{b}\in\widehat{G}_L^n$.
    \end{itemize}
    \item For every $m\in\mathbb{N}$, we define the structure $m\widehat{G}_L$ as following:
    \begin{itemize}
        \item The underlying metric space is $m\times\widehat{G}_L$, where \[
d((i,b),(j,c))=
\begin{cases}
d(b,c), & i=j,\\
\infty, & \text{otherwise}.
\end{cases}
\]
        \item For every $\bar{a}\in\widehat{G}_L^n$, add an $n$-ary predicate $P_{\bar{a}}$. Define  \[
P_{\bar{a}}(\bar{i},\bar{b}^\prime)=
\begin{cases}
d(\bar{b},G\bar{a}), &i_{j_1}=i_{j_2}\text{ for all }0\leq j_1,j_2<n,\\
\infty, & \text{otherwise}.
\end{cases}
\]
        \item For every $0\leq i<m$, add a unary predicate $P_i$. Define \[
P_i(j,b)=
\begin{cases}
0, & i=j,\\
\infty, & \text{otherwise}.
\end{cases}
\]
    \end{itemize}

    \item We define the structure $M_{G,H}$ to be
    \begin{itemize}
        \item The underlying metric space is $X\times\widehat{G}_L$ where \[
d((x_1,a),(x_2,b))=
\begin{cases}
d(a,b) & x_1= x_2,\\
\infty, & \text{otherwise}.
\end{cases}
\]
\item For every $\bar{a}\in\widehat{G}_L^n$, add an $n$-ary predicate $P_{\bar{a}}$. Define \[
P_{\bar{a}}(\bar{x},\bar{b})=
\begin{cases}
d(\bar{b},G\bar{a}) & x_i=x_j\text{ for all }0\leq i,j<n,\\
\infty, & \text{otherwise}.
\end{cases}
\]
\item For every $\bar{x}\in X^n$, add an $n$-ary predicate $P_{\bar{x}}$. Define \[
P_{\bar{x}}(\bar{x}^\prime,\bar{b})
\begin{cases}
0 & \bar{x}^\prime\in H\cdot\bar{x}\\
\infty, & \text{otherwise}.
\end{cases}
\]

    \end{itemize}
    \end{enumerate}
\end{definition}

The construction in Definition \ref{Constructions}(i) is a well known construction that yields a structure whose automorphism group is the given $H$ (see, e.g., \cite[Lemma 4.1.1]{Macpherson}). The construction in Definition \ref{Constructions}(ii) is by Melleray and first appears in \cite{Melleray}, while the notation is from \cite{Local}. Definition \ref{Constructions}(iii) can be seen as a special case of Definition \ref{Constructions}(iv) with $|X|=m$ and $H$ trivial. Finally, Definition \ref{Constructions}(iv) can be seen as a continuous generalization of a special case of \cite[Definition 2.26]{GuingonaParnesScow23} (see also Proposition 2.29 therein). Observe that $H\ltimes G^X$ acts on $M_{G,H}$ by $(h,f)(\bar{x},\bar{b})=(h(\bar{x}),f(\bar{x})\bar{b})$, where $h\in H$, $f\in G^X$, $\bar{x}\in X^n$, and $\bar{b}\in \widehat{G}_L^n$. The next proposition follows.

\begin{proposition}
    Let $G$ be a Polish group, $X$ be a countable set, and $H$ be a closed subgroup of $S_X$. Then
    \begin{enumerate}
        \item $\mathrm{Aut}(X_H)=H$.
        \item $\mathrm{Aut}(\widehat{G}_L^G)=G$.
        \item $\mathrm{Aut}(m\widehat{G}_L)=G^m$.
        \item $\mathrm{Aut}(M_{G,H})=H\ltimes G^X$.
    \end{enumerate}
\end{proposition}

\begin{convention}
    Let $G$ be a Polish group, $X$ be a countable set, and $H$ be a closed subgroup of $S_X$. Assume that $\bar{c}=(\bar{x},\bar{b})\in M_{G,H}^n$, where $\bar{x}\in X^n$ and $\bar{b}\in\widehat{G}_L^n$. We may reorder the elements of the tuple $\bar{c}$ so that it is written in the form  $$\bar{c}=(\bar{x},(b_{i_0},b_{i_0+1},\ldots,b_{i_1},b_{i_1+1},\ldots,b_{i_{m-1}},\ldots,b_n))$$ where for all $0\leq i<n$ and $0\leq j<m-1$, $i_j\leq i<{i_{j+1}}$ implies $x_i=x_{i_j}$ and $i_{m-1}\leq i$ implies $x_i=x_{i_{m-1}}$.

    Throughout the rest of the paper, whenever a tuple $\bar{c}\in M_{G,H}^n$ is taken arbitrarily, we will assume that it is of the form above. We will then be able to view $\bar{b}$ as an element of $(m\widehat{G}_L)^n$. Thus, for any element $\bar{g}=(g_0,\ldots,g_{m-1})\in G^m$, we get $$\bar{g}\bar{b}=(g_0b_{i_0},g_0b_{i_0+1},\ldots,g_1b_{i_1},g_1b_{i_1+1},\ldots,g_{m-1}b_{i_{m-1}},\ldots,g_{m-1}b_n).$$

    Moreover, for every $0\leq j<m-1$, we will always let $e_j=(b_{i_j},\ldots,b_{i_{j+1}})$, and we will take $e_{m-1}=(b_{i_{m-1}},\ldots,b_n)$. For every $0\leq j<m$, we will view $e_j$ as a tuple in the structure $\widehat{G}_L^G$.
\end{convention}

\begin{notation}
    Let $G$ be a Polish group, $X$ be a countable set, $H$ be a closed subgroup of $S_X$, $K=H\ltimes G^X$, and $\bar{c}=(\bar{x},\bar{b})\in M_{G,H}^n$.
    
    Let $S_1\subseteq W_{H,\bar{x}}$ and $S_2\subseteq W_{G^m,\bar{b}}$. We define $$\tilde{S}_1=\{[\bar{c},(h\bar{x},\bar{b})]:[\bar{x},h\bar{x}]\in S_1\}$$ and $$\tilde{S}_2=\{[\bar{c},(\bar{x},\bar{g}\bar{b})]:[\bar{b},\bar{g}\bar{b}]\in S_2\}.$$
\end{notation}

\begin{lemma}\label{Finiteness of tilde}
    Let $G$ be a Polish group, $X$ be a countable set, $H$ be a closed subgroup of $S_X$, $K=H\ltimes G^X$, and $\bar{c}=(\bar{x},\bar{b})\in M_{G,H}^n$. 
    
    Let $S_1\subseteq W_{H,\bar{x}}$ and $S_2\subseteq W_{G^m,\bar{b}}$ be finite, reflexive, and symmetric sets. Then, $\tilde{S}_1$ and $\tilde{S}_2$ are finite, reflexive, and symmetric sets.
\end{lemma}

\begin{proof}
    For $\tilde{S}_1$: Since $S_1$ is reflexive, $[\bar{x},\bar{x}]\in S_1$. Thus, $$[\bar{c},\bar{c}]=[\bar{c},(\bar{x},\bar{b})]\in\tilde{S}_1.$$
    
    Let $[\bar{c},(h\bar{x},\bar{b})]\in\tilde{S}_1$ be arbitrary. It follows that $[\bar{x},h\bar{x}]\in S_1$. By symmetry of $S_1$, $[h\bar{x},\bar{x}]\in S_1$. Thus, $[(h\bar{x},\bar{b}),\bar{c}]\in\tilde{S}_1$. Therefore, $\tilde{S}_1$ is symmetric.

    Let $h_1,h_2\in H$ be arbitrary, and assume $[\bar{x},h_1\bar{x}]=[\bar{x},h_2\bar{x}]$. It follows that there exists $h\in H$ such that $$h\cdot(\bar{x},h_1\bar{x})=(h\bar{x},hh_1\bar{x})=(\bar{x},h_2\bar{x}).$$ Define $k=(h,(1_G))$. Then, $$k\cdot(\bar{c},(h_1\bar{x},\bar{b}))=((h\bar{x},\bar{b}),(hh_1\bar{x},\bar{b}))=(\bar{c},(h_2\bar{x},\bar{b})).$$ Therefore, the finiteness of $S_1$ implies that $\tilde{S}_1$ is finite.

    For $\tilde{S}_2$: Reflexivity and symmetry are analogous to the arguments for $\tilde{S}_1$.

    Let $\bar{g},\bar{g}^\prime\in G^m$ be arbitrary. Assume $[\bar{b},\bar{g}\bar{b}]=[\bar{b},\bar{g}^\prime\bar{b}]$. It follows that there exists $\bar{g}^{\prime\prime}\in G^m$ such that $$g^{\prime\prime}\cdot(\bar{b},\bar{g}\bar{b})=(g^{\prime\prime}\bar{b},g^{\prime\prime}\bar{g}\bar{b})=(\bar{b},\bar{g}^\prime\bar{b}).$$ Define $k=(1_H,f)$ where
\[
f(x)=
\begin{cases}
g_j^{\prime\prime}, & x=x_{i_j}\\
1_G, & \text{otherwise}.
\end{cases}
\]
    Then, $$k\cdot(\bar{c},(\bar{x},\bar{g}\bar{b}))=((\bar{x},\bar{g}^{\prime\prime}\bar{b}),(\bar{x},\bar{g}^{\prime\prime}\bar{g}\bar{b}))=(\bar{c},(\bar{x},\bar{g}^\prime\bar{b})).$$ Therefore, the finiteness of $S_2$ implies that $\tilde{S}_2$ is finite.
\end{proof}

\begin{lemma}\label{Lemma 1}
    Let $G$ be a Polish group, $X$ be a countable set, and $H$ be a closed subgroup of $S_X$. If $G$ and $H$ are coarsely bounded, then $H\ltimes G^X$ is coarsely bounded.
\end{lemma}

\begin{proof}
        Let $\bar{c}=(\bar{x},\bar{b})\in M_{G,H}^n$ and $\epsilon>0$ be arbitrary, and let $K=H\ltimes G^X$. Since $H$ is coarsely bounded and $X$ is discrete, Lemma \ref{First equiv} and Remark \ref{CB for discrete} allow us to find a finite, reflexive, and symmetric subset $S_1\subseteq W_{H,\bar{x}}$ such that the graph $\Gamma_{\bar{x},S_1}$ has finite diameter, which we will call $s_1$.

        Since $G$ is coarsely bounded, for every $e_j$, there exists a finite, reflexive, and symmetric subset $S_{2,j}\subseteq W_{G,e_j}$ such that the graph $\Gamma_{\widehat{G}_L^G,e_j,S_{2,j},\epsilon}$ has finite diameter, which we will call $s_{2,j}$. Let $s_2=\max(s_{2,0},\ldots,s_{2,m-1})$.
        
        Now, define $$S_2=\{[\bar{b},\bar{g}\bar{b}]:\forall j\in\{0,\ldots,m-1\}\text{ }([e_j,g_je_j]\in S_{2,j})\}\text{,}$$ Then, take $S=\tilde S_1\cup\tilde S_2$. Since $S_{2,j}$ is finite for all $0\leq j<m$, $S_2$ is finite. By Lemma \ref{Finiteness of tilde}, $\tilde{S}_1$ and $\tilde{S}_2$ are finite, reflexive, and symmetric, so $S$ is finite, reflexive and symmetric.
        
        Let $k\in K$ be arbitrary, and assume $k=(h,(g_x)_{x\in X})$. Then, $$k\bar{c}=(h(\bar{x}),g_{x_0}(b_0),\ldots,g_{x_{n-1}}(b_{n-1})).$$ If $x_i=x_{i^\prime}$, then $g_{x_{i}}=g_{x_{i^\prime}}$. Thus, by renaming the subscripts, we can write $$k\bar{c}=(h\bar{x},g_0e_0,\ldots,g_{m-1}e_{m-1})=(h\bar{x},\bar{g}\bar{b})$$ where $\bar{g}=(g_0,\ldots,g_{m-1})$. Since $\Gamma_{\bar{x},S_1}$ has diameter $s_1$, we can find a path $$\bar{x}=h_0^\prime\bar{x},\ldots,h_r^\prime\bar{x}=h\bar{x}$$ where $r\leq s_1$. Moreover, for every $0\leq j<m$, $\Gamma_{e_j,S_{2,j},\epsilon}$ has diameter $s_{2,j}$, and so we can find a path $$e_j=g_{0,j}^\prime e_j,\ldots,g_{\ell,j}^\prime e_j=g_je_j$$ in $\Gamma_{e_j,S_{2,j},\epsilon}$ where $\ell\leq s_{2,j}$. For every $\ell<t\leq s_2$, take $g_{t,j}^\prime=g_{j}^\prime$. Then, we get a path $$\bar{b}=\bar{g}_0^\prime\bar{b},\ldots,\bar{g}_{s_2}^\prime\bar{b}=\bar{g}\bar{b}$$ in $\Gamma_{m\widehat{G}_L,\bar{b},S_2,\epsilon}$.

        We want to find a path between $\bar{c}$ and $k(\bar{c})$ in $\Gamma_{\bar{c},S,\epsilon}$ that has length at most $s_1+s_2$. We will construct such a path in two steps.

        \textbf{Step 1:} We claim that $$(\bar{x},\bar{b})=(h_0^\prime\bar{x},\bar{b}),\ldots,(h_r^\prime\bar{x},\bar{b})=(h\bar{x},\bar{b})$$ is a path in $\Gamma_{\bar{c},S,\epsilon}$. For every $0\leq u<r$, $(h_u^\prime\bar{x},h_{u+1}^\prime\bar{x})$ is an edge in $\Gamma_{\bar{x},S_1}$, and so $$[h_u^\prime\bar{x},h_{u+1}^\prime\bar{x}]\in S_1.$$ Thus, $$[(h_u^\prime\bar{x},\bar{b}),(h_{u+1}^\prime\bar{x},\bar{b})]\in\tilde{S}_1\subseteq S.$$ Therefore, $((h_u^\prime\bar{x},\bar{b}),(h_{u+1}^\prime\bar{x},\bar{b}))$ is an edge in $\Gamma_{\bar{c},S,\epsilon}$. Since $r\leq s_1$, we have found a path of length at most $s_1$ from the vertex $(\bar{x},\bar{b})$ to the vertex $(h\bar{x},\bar{b})$.

    \textbf{Step 2:} We claim that $$(h\bar{x},\bar{b})=(h\bar{x},\bar{g}_0^\prime\bar{b}),(h\bar{x},\bar{g}_1^\prime\bar{b}),\ldots,(h\bar{x},\bar{g}_{s_2}^\prime\bar{b})=(h\bar{x},\bar{g}\bar{b})$$ is a path in $\Gamma_{\bar{c},S,\epsilon}$. For every $0\leq v<s_2$, $(\bar{g}_v^\prime\bar{b},\bar{g}_{v+1}^\prime\bar{b})$ is an edge in $\Gamma_{\bar{b},S_2,\epsilon}$, and so $$d^\prime([\bar{g}_v^\prime\bar{b},\bar{g}_{v+1}^\prime\bar{b}],S_2)<\epsilon.$$ Therefore, we can find $[\bar{b},\bar{g}^\prime\bar{b}]\in S_2$ and $\bar{g}^{\prime\prime}\in G^m$ such that $$d((\bar{g}_v^\prime\bar{b},\bar{g}_{v+1}^\prime\bar{b}),\bar{g}^{\prime\prime}\cdot(\bar{b},g^\prime\bar{b}))<\epsilon.$$ Define $k_2=(h,f)$ where
\[
f(x)=
\begin{cases}
g_j^{\prime\prime}, & x=x_{i_j}\text{ where }0\leq j<m,\\
1_G, & \text{otherwise}.
\end{cases}
\]
        Then, $$d\Big(\big((h\bar{x},\bar{g}_v^\prime\bar{b}),(h\bar{x},\bar{g}_{v+1}^\prime\bar{b})\big),k_2\cdot\big((\bar{x},\bar{b}),(\bar{x},\bar{g}^\prime\bar{b})\big)\Big)<\epsilon.$$ Therefore, $$d^\prime\Big([(h\bar{x},\bar{g}_v^\prime\bar{b}),(h\bar{x},\bar{g}_{v+1}^\prime\bar{b})],[(\bar{x},\bar{b}),(\bar{x},\bar{g}^\prime\bar{b})]\Big)<\epsilon.$$ Since $[(\bar{x},\bar{b}),(\bar{x},\bar{g}^\prime\bar{b})]\in \tilde S_2\subseteq S$, we get that $((h\bar{x},\bar{g}_v^\prime\bar{b}),(h\bar{x},\bar{g}_{v+1}^\prime\bar{b}))$ is an edge in $\Gamma_{\bar{c},S,\epsilon}$. Thus, we have found a path of length $s_2$ from the vertex $(h\bar{x},\bar{b})$ to the vertex $(h\bar{x},\bar{g}\bar{b})$.

        Combining steps $1$ and $2$ gives us a path in $\Gamma_{\bar{c},S,\epsilon}$ from $\bar{c}$ to $k\bar{c}$ of length at most $s_1+s_2$. Now, let $k_1^\prime,k_2^\prime\in K$ be arbitrary. We can find a path $P_2$ in $\Gamma_{\bar{c},S,\epsilon}$ from $\bar{c}$ to $k_2^\prime\bar{c}$ of length at most $s_1+s_2$. Since Lemma \ref{Graph is undirected} implies that the graph relation of $\Gamma_{\bar{c},S,\epsilon}$ is symmetric, we can find a path $P_1$ in $\Gamma_{\bar{c},S,\epsilon}$ from $k_1^\prime\bar{c}$ to $\bar{c}$ of length at most $s_1+s_2$.  Concatenating the paths $P_1$ and $P_2$ yields a path in $\Gamma_{\bar{c},S,\epsilon}$ of length $2s_1+2s_2$ from $k_1^\prime\bar{c}$ to $k_2^\prime\bar{c}$. Since $k_1^\prime$ and $k_2^\prime$ were chosen arbitrarily, the graph $\Gamma_{\bar{c},S,\epsilon}$ has diameter at most $2s_1+2s_2$. Since $\bar{c}$ and $\epsilon$ were arbitrarily chosen, $K$ is coarsely bounded. 
\end{proof}

\begin{lemma}\label{Neumann}
    Let $X$ be a countable set and $H$ be a subset of $S_X$. Assume that for every $x\in X$, $H\cdot x$ is infinite. Then, for any $\bar{x}\in X^n$, there exists $h_{\bar{x}}\in H$ such that $h_{\bar{x}}(x_i)\neq x_j$ for all $0\leq i,j<n$.
\end{lemma}

\begin{proof}
    See \cite[Lemma 2.3]{Neumann76}.
\end{proof}

\begin{lemma}\label{Lemma 2}
    Let $G$ be a Polish group, $X$ be a countable set, and $H$ be a closed subgroup of $S_X$. Assume that $H$ is coarsely bounded and for every $x\in X$, $H\cdot x$ is infinite. Then $H\ltimes G^X$ is coarsely bounded.
\end{lemma}

\begin{proof}
        Let $\bar{c}=(\bar{x},\bar{b})\in M_{G,H}^n$ and $\epsilon>0$ be arbitrary, and let $K=H\ltimes G^X$. By coarse boundedness of $H$, we can find a finite, reflexive, and symmetric subset $S_1\subseteq W_{H,\bar{x}}$ such that the graph $\Gamma_{\bar{x},S_1,\epsilon}$ has finite diameter, which we will call $s_1$. By assumption, $H\cdot x$ is infinite for every $x\in X$. By Lemma \ref{Neumann}, we can find $h_{\bar{x}}\in H$ such that $h_{\bar{x}}(x_i)\neq x_j$ for all $0\leq i,j<n$.

        Let $$S^\prime=\{[\bar{c},\bar{c}],[\bar{c},(h_{\bar{x}}\bar{x},\bar{b})],[\bar{c},(h_{\bar{x}}^{-1}\bar{x},\bar{b})]\},$$ and take $S=\tilde S_1\cup S^\prime$. By Lemma \ref{Finiteness of tilde}, $S_2$ is finite, reflexive and symmetric. Hence, $S$ is finite, reflexive, and symmetric.
        
        Let $k=(h,(g_x)_{x\in X})\in K$ be arbitrary, and write $k\bar{c}=(h\bar{x},\bar{g}\bar{b})$ as in the proof of Lemma \ref{Lemma 1}. Since $\Gamma_{\bar{x},S_1,\epsilon}$ has diameter $s_1$, we can find a path $$\bar{x}=h_0^\prime\bar{x},\ldots,h_r^\prime\bar{x}=h\bar{x}$$ where $r\leq s_1$.

        We will now construct a path from $\bar{c}$ to $k\bar{c}$ in $\Gamma_{\bar{c},S,\epsilon}$ of length at most $s_1+2$. We will construct the path in three steps.

        \textbf{Step 1:} This is identical to Step 1 in the proof of Lemma \ref{Lemma 1}. We construct a path from the vertex $(\bar{x},\bar{b})$ to the vertex $(h\bar{x},\bar{b})$ of length at most $s_1$.

        \textbf{Step 2:} We claim that $$((h\bar{x},\bar{b}),(hh_{\bar{x}}\bar{x},\bar{g}\bar{b}))$$ is an edge in $\Gamma_{\bar{c},S,\epsilon}$. Define $k_1=(h,f_1)$ where
\[
f_1(x)=
\begin{cases}
g_j, & x=h_{\bar{x}}(x_{i_j})\text{ where }0\leq j<m,\\
1_G, & \text{otherwise}.
\end{cases}
\]
        
        Then, $$k_1\cdot(\bar{c},(h_{\bar{x}}\bar{x},\bar{b}))=((h\bar{x},\bar{b}),(hh_{\bar{x}}\bar{x},\bar{g}\bar{b})).$$ Since $K\cdot(\bar{c},(h_{\bar{x}}\bar{x},\bar{b}))\in S_2\subseteq S$, we are done.

        \textbf{Step 3:} We claim that  $((hh_{\bar{x}}\bar{x},\bar{g}\bar{b}),(h\bar{x},\bar{g}\bar{b}))$ is an edge in $\Gamma_{\bar{c},S,\epsilon}$. Define $k_2=(h,f_2)$ where
\[
f_2(x)=
\begin{cases}
g_j, & (x=x_{i_j} \lor x=h_{\bar{x}}(x_{i_j})) \text{ where } 0\leq j<m,\\
1_G, & \text{otherwise}.
\end{cases}
\]
        Then, $$k_2\cdot((h_{\bar{x}}\bar{x},\bar{b}),\bar{c})=((hh_{\bar{x}}\bar{x},\bar{g}\bar{b}),(h\bar{x},\bar{g}\bar{b})).$$

        Since $[(h_{\bar{x}}\bar{x},\bar{b}),\bar{c}]=[\bar{c},(h_{\bar{x}}^{-1}\bar{x},\bar{b})]\in S$, we are done.

        Combining the three steps, together with the symmetry of the graph relation implied by Lemma \ref{Graph is undirected}, we get that $\Gamma_{\bar{c},S,\epsilon}$ has diameter at most $2s_1+4$. Hence, $K$ is coarsely bounded.
\end{proof}

\begin{lemma}\label{Lemma 3}
    Let $G$ be a Polish group, $X$ be a countable set, and $H$ be a closed subgroup of $S_X$. Assume that $H\ltimes G^X$ is coarsely bounded. Then $H$ is coarsely bounded.

\end{lemma}

\begin{proof}
        Let $\bar{x}\in X^n$ and $\epsilon>0$ be arbitrary. Consider the structure $M_{G,H}$, and consider the tuple $\bar{c}=(\bar{x},(1_G,\ldots,1_G))\in M_{G,H}^n$. Let $K=H\ltimes G^X$. Since $K$ is coarsely bounded, we can find a finite, reflexive, and symmetric $S\subseteq W_{K,\bar{c}}$ such that the graph $\Gamma_{\bar{c},S,\epsilon}$ has finite diameter. Let $s$ be that diameter. Let $$S_1=\{[\bar{x},h\bar{x}]:\exists f,k\text{ }([\bar{c},k\bar{c}]\in S\wedge(h,f)=k)\}.$$ By reflexivity of $S$, $[\bar{c},\bar{c}]\in S$. Thus, $S_1$ is reflexive. For symmetry of $S_1$, let $[\bar{x},h\bar{x}]\in S_1$. By definition of $S_1$, there exist $f\in G^X$ and $k\in K$ such that $[\bar{c},k\bar{c}]\in S$ and $(h,f)=k$. By symmetry of $S$, $$[\bar{c},k^{-1}\bar{c}]=[k\bar{c},\bar{c}]\in S.$$ Observe that there exists $f^\prime\in G^X$ such that $(h^{-1},f^\prime)=k^{-1}$. Thus, we get $$[h\bar{x},\bar{x}]=[\bar{x},h^{-1}\bar{x}]\in S_1.$$
        
        For finiteness of $S_1$, let $k_1=(h_1,f_1)$ and $k_2=(h_2,f_2)$ be elements of $K$ such that $$[\bar{c},k_1\bar{c}]=[\bar{c},k_2\bar{c}]\in S.$$ It follows that there exists $k^\prime=(f^\prime,h^\prime)\in K$ such that $$k^\prime\cdot(\bar{c},k_1\bar{c})=(\bar{c},k_2\bar{c}).$$ It follows that $$h^\prime\cdot(\bar{x},h_1\bar{x})=(\bar{x},h_2\bar{x}).$$ Thus, $$[\bar{x},h_1\bar{x}]=[\bar{x},h_2\bar{x}].$$ Hence, the finiteness of $S$ implies that $S_1$ is finite.
        
        Let $\tilde{h}_1,\tilde{h}_2\in H$ be arbitrary. Since $\Gamma_{\bar{c},S,\epsilon}$ has diameter $s$, there exists a path $$(\tilde{h}_1\bar{x},(1_G,\ldots,1_G))=k_0^\prime\bar{c},\ldots,k_{r}^\prime\bar{c}=(\tilde{h}_2\bar{x},(1_G,\ldots,1_G))$$ where $r\leq s$. Assume that $k_u^\prime=(h_u^\prime,f_u^\prime)$ for every $0\leq u<r$. We claim that $$\tilde{h}_1\bar{x}=h_0^\prime\bar{x},\ldots,h_r^\prime=\tilde{h}_2\bar{x}$$ is a path in $\Gamma_{\bar{x},S_1,\epsilon}$. For any $0\leq u<r$, $(k_u^\prime\bar{c},k_{u+1}^\prime\bar{c})$ is an edge in $\Gamma_{\bar{c},S,\epsilon}$, and so $$d^\prime([k_u^\prime\bar{c},k_{u+1}^\prime\bar{c}],S)<\epsilon.$$ Therefore, we can find $\tilde{k}=(\tilde{h},\tilde{f})$ and $k^{\prime\prime}=(h^{\prime\prime},f^{\prime\prime})$ in $K$ such that $[\bar{c},\tilde{k}\bar{c}]\in S$ and $$d(k^{\prime\prime}\cdot(k_u^\prime\bar{c},k_{u+1}^\prime\bar{c}),(\bar{c},\tilde{k}\bar{c}))<\epsilon.$$ Hence, $$d(h^{\prime\prime}\cdot(h_u^\prime\bar{c},h_{u+1}^\prime\bar{c}),(\bar{c},\tilde{h}\bar{c}))<\epsilon.$$ By definition of $S_1$, $[\bar{c},\tilde{h}\bar{c}]\in S_1$. Therefore, $\Gamma_{\bar{x},S_1,\epsilon}$ has diameter $s$, and so $H$ is coarsely bounded.
\end{proof}

\begin{lemma}\label{Lemma 4}
    Let $G$ be a Polish group, $X$ be a countable set, and $H$ be a closed subgroup of $S_X$. Assume that $H\ltimes G^X$ is coarsely bounded. Then, $G$ is coarsely bounded or for every $x\in X$, $H\cdot x$ is infinite.
\end{lemma}

\begin{proof}
    Assume that there is $x^\prime\in X$ such that $H\cdot x^\prime$ is finite. We will show that $G$ is coarsely bounded, Let $\bar{b}\in\widehat{G}_L^n$ and $\epsilon>0$ be arbitrary. Assume that $H\cdot x^\prime=\{x_0,\ldots,x_{m-1}\}$. Consider the structure $M_{G,H}$, and consider the tuple $$\bar{c}=\Big(\big((x_0,\ldots,x_0),\bar{b}\big),\ldots,\big((x_{m-1},\ldots,x_{m-1}),\bar{b}\big)\Big)\in M_{G,H}^{nm}.$$ Let $K=H\ltimes G^X$. Since $K$ is coarsely bounded, we can find a finite, reflexive, and symmetric subset $S\subseteq W_{K,\bar{c}}$ such that $\Gamma_{\bar{c},S,\epsilon}$ has finite diameter. Let $s$ be that diameter, and let 
    \begin{multline*}
        S_2=\{[\bar{b},g\bar{b}]:\exists k,f,h\text{ }([\bar{c},k\bar{c}]\in S\wedge k=(h,f)\text{ }\wedge\\(f(x_0)=g\lor\ldots\lor f(x_{m-1})=g))\}.
    \end{multline*}
    
    Reflexivity and symmetry of $S_2$ follow from the reflexivity and symmetry of $S$. For finiteness, let $k_1=(h_1,f_1)$ and $k_2=(h_2,f_2)$ be arbitrary elements of $K$, and assume that $$[\bar{c},k_1\bar{c}]=[\bar{c},k_2\bar{c}].$$ It follows that there exists $k^\prime=(h^\prime,f^\prime)\in K$ such that $$k^\prime\cdot(\bar{c},k_1\bar{c})=(\bar{c},k_2\bar{c}).$$ Let $0\leq i<m$ be arbitrary. Since $k^\prime k_1\bar{c}=k_2\bar{c}$, $$(h^\prime h_1(x_i),f^\prime (h_1(x_i))f_1(x_i)\bar{b})=(h_2(x_i),f_2(x_i)\bar{b}).$$ In particular, $$f^\prime(h_1(x_i))f_1(x_i)\bar{b}=f_2(x_i)\bar{b}.$$ Since $H\cdot x^\prime=\{x_0,\ldots,x_{m-1}\}$, $h_1(x_i)=x_j$ for some $0\leq j<m$. Thus, $$f^\prime(x_j)f_1(x_i)\bar{b}=f_2(x_i)\bar{b}.$$ Since $k^\prime\bar{c}=\bar{c}$, $f^\prime(x_j)\bar{b}=\bar{b}$. Therefore, $$f^\prime(x_j)\cdot(\bar{b},f_1(x_i)\bar{b})=(\bar{b},f_2(x_i)\bar{b}).$$ Hence, $$[\bar{b},f_1(x_i)\bar{b}]_G=[\bar{b},f_2(x_i)\bar{b}]_G.$$ It follows that each element in $S$ induces at most $m$ elements of $S_2$. Thus, $|S_2|\leq m|S|$. Now, let $g_1,g_2\in G$ be arbitrary. Let $\tilde{k}_1=(1_H,\tilde{f}_1)$ and $\tilde{k}_2=(1_H,\tilde{f}_2)$ such that
    
\[
\tilde{f}_1(x)=
\begin{cases}
g_1, & x\in H\cdot x^\prime \\
1_G, & \text{otherwise}.
\end{cases}
\] and 
\[
\tilde{f}_2(x)=
\begin{cases}
g_2, & x\in H\cdot x^\prime \\
1_G, & \text{otherwise}.
\end{cases}
\] 
    Then, $$\tilde{k}_1\bar{c}=\Big(\big((x_0,\ldots,x_0),g_1\bar{b}\big),\ldots,\big((x_{m-1},\ldots,x_{m-1}),g_1\bar{b}\big)\Big)$$ and $$\tilde{k}_2\bar{c}=\Big(\big((x_0,\ldots,x_0),g_2\bar{b}\big),\ldots,\big((x_{m-1},\ldots,x_{m-1}),g_2\bar{b}\big)\Big).$$ Since $\Gamma_{\bar{c},S,\epsilon}$ has finite diameter, there exists a path $$\tilde{k}_1\bar{c}=k_0^\prime\bar{c},\ldots,k_{r}^\prime\bar{c}=\tilde{k}_2\bar{c}.$$ where $r\leq s$. For every $0\leq j\leq r$, assume $k_j^\prime=(h_j^\prime,f_j^\prime)$. Let $y_0=x_0$, and for every $0<j\leq r$, define $y_j=h_j^{\prime-1}h_{j-1}^\prime(y_{j-1})$. For every $0\leq j\leq r$, let $g_j^\prime=f_j^\prime(y_j)$.
    
    We claim that $$g_1\bar{b}=g_0^\prime\bar{b},\ldots,g_r^\prime\bar{b}=g_2\bar{b}$$ is a path in $\Gamma_{\widehat{G}_L^G,\bar{b},S_2,\epsilon}$. For every $0\leq v<r$, we have that $$d^\prime([\bar{c},k_{v+1}^{\prime-1}k_v^\prime\bar{c}],S)<\epsilon.$$ Therefore, we can find $\tilde{k}=(\tilde{h},\tilde{f})$ and $k^{\prime\prime}=(h^{\prime\prime},f^{\prime\prime})$ in $K$ such that $[\bar{c},\tilde{k}\bar{c}]\in S$ and $$d(k^{\prime\prime}\cdot(\bar{c},\tilde{k}\bar{c}),(\bar{c},k_{v+1}^{\prime-1}k_v^\prime\bar{c}))<\epsilon.$$ Since $d(k^{\prime\prime}\bar{c},\bar{c})<\epsilon$, we get that $$d(f^{\prime\prime}(\tilde{h}(y_v))\bar{b},\bar{b})<\epsilon.$$ Now, let $\hat{k}_1=k^{\prime\prime}\tilde{k}$ and $\hat{k}_2=k_{v+1}^{\prime-1}k_v^\prime$. Assume that $\hat{k}_1=(\hat{h}_1,\hat{f}_1)$ and $\hat{k}_2=(\hat{h}_2,\hat{f}_2)$. We investigate the image of $y_v$ under $\hat{f}_1$ and $\hat{f}_2$. We find that $$\hat{f}_1(y_v)=f^{\prime\prime}(\tilde{h}(y_v))\tilde{f}(y_v).$$ Note that if $k_{v+1}^{\prime-1}=(\hat{h},\hat{f})$, then $\hat{f}(x_i)=f_{v+1}^{\prime-1}(h_{v+1}^{-1}(x_i))$ for all $0\leq i<m$. Hence, $$\hat{f}_2(y_v)=f_{v+1}^{\prime-1}(h_{v+1}^{\prime-1}h_v^{\prime}(y_v))f_v^\prime(y_v)=f_{v+1}^{\prime-1}(y_{v+1})f_v^\prime(y_v).$$ Since $d(\hat{k}_1\bar{c},\hat{k}_2\bar{c})<\epsilon$, $$d(\hat{f}_1(y_v)\bar{b},\hat{f}_2(y_v)\bar{b})<\epsilon.$$ Thus, $$d(f^{\prime\prime}(\tilde{h}(y_v))\tilde{f}(y_v)\bar{b},f_{v+1}^{\prime-1}(y_{v+1})f_v^\prime(y_v)\bar{b})<\epsilon.$$ Let $\tilde{g}=\tilde{f}(y_v)$ and $g^{\prime\prime}=f^{\prime\prime}(\tilde{h}(y_v))$. We then get $$d(g^{\prime\prime}\cdot(\bar{b},\tilde{g}\bar{b}),(\bar{b},g_{v+1}^{\prime-1}g_v^\prime\bar{b}))<\epsilon$$ where $[\bar{b},\tilde{g}\bar{b}]\in S_2$.
    Therefore, $\Gamma_{\widehat{G}_L^G,\bar{b},S_2,\epsilon}$ has diameter $s$, and so $G$ is coarsely bounded.  
\end{proof}

\begin{theorem}\label{Theorem 2}
        Let $G$ be a Polish group, $X$ be a countable set, and $H$ be a closed subgroup of $S_X$. Then, $H\ltimes G^X$ is coarsely bounded if and only if the following two conditions hold:
    \begin{itemize}
        \item $H$ is coarsely bounded.
        \item $G$ is coarsely bounded or for every $x\in X$, $H\cdot x$ is infinite.
        
    \end{itemize}

\end{theorem}

\begin{proof}
        $(\Leftarrow)$: Follows by Lemma \ref{Lemma 1} and Lemma \ref{Lemma 2}.
        
        $(\Rightarrow)$: Follows by Lemma \ref{Lemma 3} and Lemma \ref{Lemma 4}.      
\end{proof}

\begin{example}\label{Example}
    Consider the models of Th$(\mathbb{Z},<)$. Any such model can be seen as a number of copies of $(\mathbb{Z},<)$, with an ordering between the copies. For example, the saturated model of Th$(\mathbb{Z},<)$ can be seen as an infinite collection copies of $(\mathbb{Z},<)$ indexed by $\mathbb{Q}$ and ordered by the usual ordering of $(\mathbb{Q},<)$. It follows that the automorphism group of the saturated model of Th$(\mathbb{Z},<)$ is $\mathrm{Aut}(\mathbb{Q})\ltimes \mathbb{Z}^\mathbb{Q}$. Since $\mathbb{Z}$ is not coarsely bounded, Theorem \ref{Theorem 2} implies that the automorphism group of a model $M$ of Th$(\mathbb{Z},<)$ is coarsely bounded if and only if for any $a\in M$, there exist $a_1,a_2\in M$ such that $a_1<a<a_2$ and neither $a_1$ nor $a_2$ are in the same copy of $(\mathbb{Z},<)$ as $a$. In particular, the automorphism group of the saturated countable model of Th$(\mathbb{Z},<)$ is coarsely bounded.
\end{example}

\begin{example}
    Consider the language $\mathcal{L}=(<,c)$ and the model $M=(\mathbb{Q},<,c)$, which is given by $\mathbb{Q}$ together with a point that is less than all points of $\mathbb{Q}$. The automorphism group $\text{Aut}(M)=\text{Aut}(\mathbb{Q},<)$ is a coarsely bounded (more generally, Roelcke precompact) closed subgroup of $S_\infty$, but the action of $\text{Aut}(M)$ on $M$ has a point that does not have an infinite orbit.

    Let $X=\mathbb{Q}\cup\{c\}$, $H=\text{Aut}(M)$, and $G$ be any coarsely bounded automorphism group. If we replace each element of $M$ by a copy of $\widehat{G}_L^G$ and take the distances between distinct copies to be $\infty$, we will obtain a structure whose automorphism group is $H\ltimes G^X$. In this case, $G$ and $H$ are coarsely bounded, but $|H\cdot c|=1$. This example, together with example \ref{Example}, show that neither of the two conditions in the second point of Theorem \ref{Theorem 2} imply the other when $H\ltimes G^X$ is coarsely bounded. Indeed, it may also be the case that both conditions are true when $H\ltimes G^X$ is coarsely bounded.

\end{example}

We will now use Theorem \ref{Theorem 2} to study the automorphism groups of separable models of locally $\aleph_0$-categorical theories. These theories were introduced and studied by Ben Yaacov and Tsankov in \cite{Local}.

For a definition of approximate $\aleph_0$-saturation, we will use the equivalent characterization of approximate $\aleph_0$-saturation provided in \cite[Fact 1.4]{d-finiteness}.

\begin{definition}
    We say that a structure $M$ is \textit{approximately $\aleph_0$-saturated} if for every $\bar{a}\in M^n$, every type $p(\bar{x},\bar{a})$ in countably many variables, and every $\epsilon>0$, there is a tuple $\bar{a}^\prime\in M^n$ such that $d(\bar{a},\bar{a}^\prime)<\epsilon$ and $p(\bar{x},a^\prime)$ is realized in $M$. If $M$ is separable and approximately $\aleph_0$-saturated, we say that $M$ is \textit{saturated}.
\end{definition}

\begin{definition}
    Let $M$ be a separable structure. We say that $M$ is \textit{homogeneous} if for all tuples $\bar{a},\bar{b}\in M^n$, $\mathrm{tp}(\bar{a})=\mathrm{tp}(\bar{b})$ if and only if $[\bar{a}]=[\bar{b}]$.
\end{definition}

\begin{proposition}\label{Proposition}
    Let $T$ be a locally $\aleph_0$-categorical theory and $M\models T$ be separable. Then, there exists a countable set $X$ such that $\mathrm{Aut}(M)$ is isomorphic to $S_X\ltimes G^X$ where $G$ is the automorphism group of the local model of $T$.\\Moreover, if $T$ is not $\aleph_0$-categorical, then $X$ is infinite if and only if $M$ is saturated.
\end{proposition}

\begin{proof}
    By the local Ryll-Nardzewski Theorem \cite[Theorem 3.8]{Local}, the isomorphism type of $M$ is determined by the number of local components in $M$. By \cite[Theorem 2.7]{Local}, $M$ admits a metric satisfying $d(a,b)<\infty$ if and only if $a$ and $b$ are in the same local component. For every local component $N$, $\mathrm{Aut}(N)=G$. Let $X$ be a set whose cardinality is the number of local components in $M$. It follows that $\mathrm{Aut}(M)=\mathrm{Aut}(M_{G,S_X})$. Thus, $\mathrm{Aut}(M)=S_X\ltimes G$.

    For the second part of the statement, observe that the saturated model of $T$ must have infinitely many components by the compactness theorem, and any two models of $T$ with infinitely many components are isomorphic.
\end{proof}

\begin{lemma}\label{Local non-saturated}
    Let $T$ be a locally $\aleph_0$-categorical theory and $M\models T$ be a separable non-saturated model. Then $\mathrm{Aut}(M)$ is locally Roelcke precompact.
\end{lemma}

\begin{proof}
    If $T$ is $\aleph_0$-categorical, then the statement is vacuously true as the only model of $T$ would be saturated. Thus, we may assume that $T$ is not $\aleph_0$-categorical. Let $G$ be automorphism group of the local model of $T$. Since $M$ is not saturated, Proposition \ref{Proposition} implies that $\mathrm{Aut}(M)=S_X\ltimes G^X$, where $X$ is a finite set. Since $G$ is locally Roelcke precompact, there exist $a\in\widehat{G}_L^n$ and $\delta>0$ such that for any $b\in\widehat{G}_L^k$ and $\epsilon>0$, there exists a finite $F\subseteq G$ such that $V_{a,\delta}\subseteq V_{b,\epsilon}FV_{b,\epsilon}$. Let $X=\{x_0,\ldots,x_{m-1}\}$. Now, take $$\bar{a}=\Big(\big((x_0,\ldots,x_0),a\big),\ldots,\big((x_{m-1},\ldots,x_{m-1}),a)\big)\Big)\in M^{nm}.$$ Let $\bar{b}\in M^k$ be arbitrary. For every $0\leq i<k$, choose $F_i$ such that $V_{a,\delta}\subseteq V_{b_i,\epsilon}F_iV_{b_i,\epsilon}$. Define $$F=\{(1_{S_X},f)\in\text{Aut}(M):f(x_0)\in F_0\wedge\ldots\wedge f(x_{k-1})\in F_k\}.$$ We claim that $V_{\bar{a},\delta}\subseteq V_{\bar{b},\epsilon}FV_{\bar{b},\epsilon}$. To see this, let $g=(1_{S_X},f)\in V_{\bar{a},\delta}$ be arbitrary. For every $0\leq i<k$, $V_{a,\delta}\subseteq V_{b_i,\epsilon}F_iV_{b_i,\epsilon}$. Thus, for every $0\leq i<k$, there exist $v_i,v_i^\prime\in V_{b_i,\epsilon}$ and $f_i\in F_i$ such that $f(x_i)=v_if_iv_i^\prime$. Let $v$, $v^\prime$, and $f^\prime$ be functions from $X$ to $G$ defined by $v(x_i)=v_i$, $v^\prime(x_i)=v_i^\prime$, and $f^\prime(x_i)=f_i$ for all $0\leq i<k$. Hence, $$g=(1_{S_X},v)(1_{S_X},f^\prime)(1_{S_X},v^\prime).$$ Since $(1_{S_X},v)\in V_{\bar{b},\epsilon}$, $(1_{S_X},v^\prime)\in V_{\bar{b},\epsilon}$, and $(1_{S_X},f^\prime)\in F$, we get $V_{\bar{a},\delta}\subseteq V_{\bar{b},\epsilon}FV_{\bar{b},\epsilon}$.
\end{proof}

\begin{lemma}\label{Not RP}
    Let $T$ be a locally $\aleph_0$-categorical theory and $M\models T$ be separable. Assume that $\mathrm{Aut}(M)$ is Roelcke precompact. Then $T$ is $\aleph_0$-categorical.
\end{lemma}

\begin{proof}
    By the local Ryll-Nardzewski Theorem \cite[Theorem 3.8]{Local}, every type of $T$ is locally isolated. Hence, every $1$-type is isolated. Since $M$ is homogeneous, it follows that $M/\!\!/G$ is compact. Since $\text{Aut}(M)$ is Roelcke precompact, \cite[Theorem 2.4]{WAP} implies that $M^n/\!\!/G$ is compact for every $n$. The continuous Ryll-Nardzewski Theorem \cite[Theorem 12.10]{BBHU} then implies that $T$ is $\aleph_0$-categorical.
\end{proof}

\begin{fact}\label{RP iff LRP and CB}
    A Polish group is Roelcke precompact if and only if it is coarsely bounded and locally Roelcke precompact.
\end{fact}

\begin{proof}
    See \cite[Corollary 15]{Zielinski}.
\end{proof}

\begin{theorem}\label{Theorem 3}
        Let $T$ be a locally $\aleph_0$-categorical theory, $M$ be a separable model of $T$, and $G=\mathrm{Aut}(M)$. Then,
    \begin{itemize}
        \item $G$ is locally Roelcke precompact if and only if $M$ is non-saturated or $T$ is $\aleph_0$-categorical.
        \item $G$ is coarsely bounded if and only if $M$ is saturated.
    \end{itemize}
\end{theorem}

\begin{proof}
For the first point:

$(\Rightarrow):$ Assume that $G$ is locally Roelcke precompact. If $M$ is saturated and $T$ is not $\aleph_0$-categorical, then Proposition \ref{Proposition} implies that $G=S_\infty\ltimes\mathrm{Aut}(N)^\mathbb{N}$ where $N$ is the unique separable local model of $T$. Thus, $G$ is coarsely bounded by Theorem \ref{Theorem 2}. Since $G$ is coarsely bounded and locally Roelcke precompact, Fact \ref{RP iff LRP and CB} implies that $G$ is Roelcke precompact. By Lemma \ref{Not RP}, this contradicts that $T$ is not $\aleph_0$-categorical.

$(\Leftarrow):$ If $T$ is $\aleph_0$-categorical, then $G$ is Roelcke precompact, and so in particular locally Roelcke precompact. If $M$ is non-saturated, then Lemma \ref{Local non-saturated} implies that $G$ is locally Roelcke precompact.

For the second point:

$(\Rightarrow):$ Assume that $G$ is coarsely bounded. If $T$ is $\aleph_0$-categorical, then $M$ is saturated and we are done. Thus, we may assume that $T$ is not $\aleph_0$-categorical. Assume, for contradiction, that $M$ is non-saturated. By Lemma \ref{Local non-saturated}, $G$ is locally Roelcke precompact. Since $G$ is coarsely bounded and locally Roelcke precompact, Fact \ref{RP iff LRP and CB} implies that $G$ is Roelcke precompact, which contradicts that $T$ is not $\aleph_0$-categorical by Lemma \ref{Not RP}.

$(\Leftarrow):$ Assume that $M$ is saturated. If $T$ is $\aleph_0$-categorical, then $G$ is Roelcke precompact, and so in particular coarsely bounded, and we are done. If $T$ is not $\aleph_0$-categorical, then $G=S_\infty\ltimes\mathrm{Aut}(N)^\mathbb{N}$ where $N$ is the unique separable local model of $T$. Thus, $G$ is coarsely bounded by Theorem \ref{Theorem 2}.
\end{proof}

\section{$\aleph_0$-stability in continuous logic and coarse boundedness}

Rosendal \cite[Theorem 6.26]{Rosendal} shows that the automorphism group of the saturated countable model of an $\aleph_0$-stable theory is coarsely bounded. The aim of this section is to generalize this result to continuous logic.

We begin by recalling some basic definitions and results concerning stability for metric structures (see \cite[Section 14]{BBHU} and \cite{StabCont} for more details on stability in continuous logic; see \cite[Table 5]{Hanson} for a comparison between properties of $\aleph_0$-stable theories in classical and continuous logic). 

\begin{definition}
    Let $T$ be a theory and $\kappa$ be an infinite cardinal. We say that $T$ is \textit{$\kappa$-stable} if for every $M\models T$ and $A\subseteq M$ such that $|A|\leq\kappa$, the density character of $S_n(A)$ is at most $\kappa$ when $S_n(A)$ is equipped with the metric topology. 
\end{definition}

Note that an $\aleph_0$-stable theory in classical logic is guaranteed to have a unique countable saturated model. In continuous logic, an $\aleph_0$-stable theory is guaranteed to have a separable saturated model (see \cite[Proposition 2.5.5]{Hanson}). Moreover, separable saturated structures that are elementarily equivalent are isomorphic (see \cite[Fact 1.5]{d-finiteness}), and so a continuous $\aleph_0$-stable theory has a unique separable saturated model. The proof of \cite[Fact 1.5]{d-finiteness} also implies that this unique separable saturated model is homogeneous.

We refer the reader to \cite[Section 3]{Topometric} and \cite[Subsection 2.2]{DefGrps} for the definition and properties of Morley ranks and non-forking extensions for $\aleph_0$-stable theories in continuous logic.

\begin{notation}
    Let $M$ be a model of an $\aleph_0$-stable theory, and let $a,b\in M^n$. We will write $a\ind_\emptyset b$ whenever $\mathrm{tp}(a/b)$ is a non-forking extension of $\mathrm{tp}(a)$.
\end{notation}

\begin{proposition}\label{NF extensions}
    Let $M$ be the separable saturated model of an $\aleph_0$-stable theory, $a\in M^n$, $B\subseteq M$. Then the set of non-forking extensions of $\mathrm{tp}(a)$ in $S_n(B)$ is totally bounded. 
\end{proposition}

\begin{proof}
    Follows from the proof of \cite[Proposition 2.12]{DefGrps}.
\end{proof}

\begin{theorem}\label{Theorem 4}
Let $M$ be the separable saturated model of an $\aleph_0$-stable theory. Then $\mathrm{Aut}(M)$ is coarsely bounded.
\end{theorem}

\begin{proof}
    Let $G=\mathrm{Aut}(M)$. Let $a\in M^n$ and $\epsilon>0$ be arbitrary. We will find a finite set $F\subseteq G$ such that $G\subseteq (V_{a,8\epsilon}FV_{a,8\epsilon})^2$. Let $X$ be the set of non-forking extensions of $\mathrm{tp}(a)$ in $S_n(a)$, and let $$X^\prime=\{\mathrm{tp}(x,y):\mathrm{tp}(x,a)\in X\}.$$ By Proposition \ref{NF extensions}, $X$ is totally bounded. Thus, $X^\prime$ is totally bounded. It follows that there exist $p_0,\ldots,p_{m-1}\in X^\prime$ such that every type in $X^\prime$ is at distance less than $\epsilon$ from some $p_i$. By saturation of $M$, we can find $b_0a_0,\ldots,b_{m-1}a_{m-1}\in M^{2n}$ such that $\mathrm{tp}(b_ia_i)=p_i$ and $d(a,a_i)<\epsilon$ for every $0\leq i<m$.

    \begin{claim}
        For any $ca^\prime\in M^{2n}$ satisfying $d(\mathrm{tp}(ca^\prime),X^\prime)<\epsilon$ and $d(a,a^\prime)<\epsilon$, there exists $h^{\prime}\in V_{a,8\epsilon}$ and $0\leq i<m$ such that $d(c,h^\prime(b_i))<4\epsilon$.
    \end{claim}

    \begin{claimproof}
        Since $d(\mathrm{tp}(ca^\prime),X^\prime)<\epsilon$, we can find $p\in X^\prime$ such that $d(\mathrm{tp}(ca^\prime),p)<\epsilon$, and so we can find $i$ such that $$d(\mathrm{tp}(ca^\prime),\mathrm{tp}(b_ia_i))<2\epsilon.$$ By the saturation of $M$, we can find $c^\prime a^{\prime\prime}$ and $b_i^\prime a_i^\prime$ such that $\mathrm{tp}(c^\prime a^{\prime\prime})=\mathrm{tp}(ca^\prime)$, $\mathrm{tp}(b_i^\prime a_i^\prime)=\mathrm{tp}(b_ia_i)$, $d(a^\prime,a^{\prime\prime})<\epsilon$, $d(a_i,a_i^\prime)<\epsilon$, and $d(c^\prime a^{\prime\prime},b_i^\prime a_i^\prime)<2\epsilon$. By homogeneity of $M$, we can find $h_1,h_2\in G$ such that $$d(h_1(ca^\prime),c^\prime a^{\prime\prime})<\epsilon$$ and $$d(h_2(b_ia_i),b_i^\prime a_i^\prime)<\epsilon.$$

        Since $d(h_1(a^\prime),a^{\prime\prime})<\epsilon$ and $d(a^\prime,a^{\prime\prime})<\epsilon$, we get $d(h_1(a^\prime),a^\prime)<2\epsilon$. Since $d(a,a^\prime)<\epsilon$, we get $d(h_1(a^\prime),a)<3\epsilon$. Since $d(h_1(a),h_1(a^\prime))<\epsilon$, we then get $d(h_1(a),a)<4\epsilon$, and so $h_1\in V_{a,4\epsilon}$. Similarly, $h_2\in V_{a,4\epsilon}$.

        Since $d(h_1(c),c^\prime)<\epsilon$, $d(h_2(b_i),b_i^\prime)<\epsilon$, and $d(c^\prime,b_i^\prime)<2\epsilon$, we get that $$d(h_1(c),h_2(b_i))<4\epsilon.$$ Hence, $$d(c,h_1^{-1}h_2(b_i))<4\epsilon.$$ Taking $h^{\prime}$ as $h_1^{-1}h_2$ completes the proof of the claim.\hfill$\qedhere_{\text{ }Claim\text{ }1}$
    \end{claimproof}

    Now, for every $i$, let $f_i\in\mathrm{Aut}(M)$ be such that $d(f_i(a),b_i)<\epsilon$. Let $$F=\{f_i:1\leq i\leq m\}\cup\{f_i^{-1}:1\leq i\leq m\}.$$

    \begin{claim}
        Let $ca^\prime\in M^{2n}$ and $k\in G$ such that $c\ind_\emptyset a^\prime$, $\mathrm{tp}(c)=\mathrm{tp}(a^\prime)=\mathrm{tp}(a)$, $d(a,a^\prime)<\epsilon$, and $d(k(a),c)<\epsilon$. Then, $k\in V_{a,8\epsilon}FV_{a,8\epsilon}$.
    \end{claim} 

    \begin{claimproof}
        Since $\mathrm{tp}(a^\prime)=\mathrm{tp}(a)$, we can find, in an elementary extension of $M$, a tuple $d$ such that $\mathrm{tp}(da)=\mathrm{tp}(ca^\prime)$. Thus, $d\ind_\emptyset a$. Hence, $\mathrm{tp}(ca^\prime)=\mathrm{tp}(da)\in X^\prime$. Then, we can use Claim 1 to find $h^\prime\in V_{a,8\epsilon}$ and $i$ such that $d(h^\prime(b_i),c)<4\epsilon$. Since $d(f_i(a),b_i)<\epsilon$, we get $$d(h^\prime f_i(a),h^\prime(b_i))<\epsilon.$$ Since $d(h^\prime(b_i),c)<4\epsilon$, we get $$d(h^\prime f_i(a),c)<5\epsilon.$$ It follows that $$d(h^\prime f_i(a),k(a))<6\epsilon.$$ Hence, $$d(k^{-1}h^\prime f_i(a),a)<6\epsilon.$$ Therefore, \[h^\prime f_i f_i^{-1}h^{\prime-1}k= k\in V_{a,8\epsilon}FV_{a,8\epsilon}.\qedhere_{\text{ }Claim\text{ }2}\]
    \end{claimproof}

    Let $g\in G$ be arbitrary. Let $p\in S_n(a\cup ga)$ be a non-forking extension of $\mathrm{tp}(a)$. By the saturation of $M$, we can find $ba^\prime e\in M^{3n}$ such that $\mathrm{tp}(ba^\prime e)=q(x,y,z)$, $d(a,a^\prime)<\epsilon$, and $d(ga,e)<\epsilon$, where $p=q(x,a,ga)$. Since $\mathrm{tp}(b)=\mathrm{tp}(a)$, we can find $h\in G$ such that $d(h(a),b)<\epsilon$.

    Now, we can see that $ba^\prime\in M^{2n}$ satisfies $b\ind_\emptyset a^\prime$, $\mathrm{tp}(b)=\mathrm{tp}(a^\prime)=\mathrm{tp}(a)$, $d(a,a^\prime)<\epsilon$, and $d(h(a),c)<\epsilon$. Thus, Claim 2 implies that $$h\in V_{a,8\epsilon}FV_{a,8\epsilon}.$$

    Moreover, as $b\ind_\emptyset e$, we get $g^{-1}b\ind_\emptyset g^{-1}e$. And since $d(ga,e)<\epsilon$, $d(a,g^{-1}e)<\epsilon$. Since $d(b,h(a))<\epsilon$, we get $d(g^{-1}b,g^{-1}h(a))<\epsilon$.

    Then, we have that $g^{-1}b\ind_\emptyset g^{-1}e$, $\mathrm{tp}(g^{-1}b)=\mathrm{tp}(g^{-1}e)=\mathrm{tp}(a)$, and $d(g^{-1}h(a),g^{-1}b)<\epsilon$. Thus, Claim 2 implies that $$g^{-1}h\in V_{a,8\epsilon}FV_{a,8\epsilon}.$$ Therefore, \[g=hh^{-1}g\in(V_{a,8\epsilon}FV_{a,8\epsilon})^2.\qedhere\]
\end{proof}

\begin{remark}
    In the statement of Claim 1 in the proof of Theorem \ref{Theorem 4}, we only needed the weaker hypothesis $\mathrm{tp}(ca^\prime)\in X^\prime$ in place of $d(\mathrm{tp}(ca^\prime),X^\prime)<\epsilon$. This is because we only use Claim 1 in the proof of Claim 2, and we showed $\mathrm{tp}(ca^\prime)\in X^\prime$ in the proof of Claim 2.
\end{remark}

Theorem \ref{Theorem 3} implies that the automorphism group of the saturated separable model of a locally $\aleph_0$-categorical theory is coarsely bounded. Theorem \ref{Theorem 4} says that the automorphism group of the saturated separable model of an $\aleph_0$-stable theory is coarsely bounded. Example \ref{Example} shows that the countable saturated model of Th$(\mathbb{Z},<)$ has a coarsely bounded automorphism group. However, Th$(\mathbb{Z},<)$ is neither locally $\aleph_0$-categorical nor $\aleph_0$-stable. The following question naturally arises.

\begin{question}
    If $M$ is a separable saturated structure, is $\text{Aut}(M)$ necessarily coarsely bounded?
\end{question}

\bibliographystyle{alpha}
\bibliography{references}

\end{document}